\documentclass[12pt]{amsart}
\usepackage{amsfonts,latexsym,rawfonts,amsmath,amssymb,amsthm,braket,cite}

\newtheorem{theorem}{Theorem}[section]
\newtheorem{lemma}[theorem]{Lemma}
\newtheorem{proposition}[theorem]{Proposition}

 \theoremstyle{definition}
\newtheorem{definition}[theorem]{Definition}

\newtheorem{Problem}[theorem]{Problem}

\theoremstyle{remark}
\newtheorem{remark}[theorem]{Remark}

\numberwithin{equation}{section}

\newcommand{\abs}[1]{\lvert#1\rvert}

\begin{document}

\title[strictly $\lambda$-convex hypersurfaces ]{strictly $\lambda$-convex hypersurfaces with prescribed $\lambda$-shifted Weingarten curvature in $\mathbb{R}^{n+1}$}

\author{Kang Xiao}
\address{Faculty of Mathematics and Statistics, Hubei Key Laboratory of Applied Mathematics, Hubei University,  Wuhan 430062, P.R. China}
\email{dalangbeikang@163.com}


%\thanks{This research was supported by funds from the National Natural Science Foundation of China No. 11971157.}
%\thanks{$\ast$ Corresponding author}

\begin{abstract}
In this paper, we study the prescribed $\lambda$-shifted Weingarten curvature problem for strictly $\lambda$-convex hypersurfaces in $\mathbb{R}^{n+1}$. We establish the curvature estimates for such hypersurfaces. These estimates, together with a constant rank theorem proved in this paper, yield an existence result for strictly $\lambda$-convex hypersurfaces.
\end{abstract}

\maketitle

%%%%%%%%%%%%%%%%%%%%%%%%%%%%%%%%%%%
\baselineskip18pt

\section{Introduction}

The classical isoperimetric problem is concerned with finding the body with the largest volume for a given surface area.
  The isoperimetric inequality states that if $\Omega\subset\mathbb{R}^{n+1}$ is an arbitrary domain, then
  \begin{equation}\label{isoperimetric-inequality}
    \mathrm{Vol}(\Omega)\leq (n+1)^{-\frac{n+1}{n}}
    \omega_{n+1}^{-\frac{1}{n}}
    \left(\mathrm{Area}
    (\partial\Omega)\right)^{\frac{n+1}{n}},
  \end{equation}
  where $\omega_{n+1}$ is the volume of the unit ball in $\mathbb{R}^{n+1}$. It is known that equality in \eqref{isoperimetric-inequality} holds if and only if $\Omega$ is a ball. In other words, the classical isoperimetric inequality asserts that among all domains of given surface area, the ball has the largest possible volume.
  
  Motivated by the classical isoperimetric problem, the reverse isoperimetric problem asks: for a given surface area, which domain has the smallest volume? Observe that without further restrictions, the volume can be arbitrarily small (the flat pancake problem \cite{Ball-1991}), so the problem becomes trivial. To make it meaningful, one must consider bodies that satisfy additional constraints. A natural choice is convexity. We recall the definition of $\lambda$-convexity:
  \begin{definition}
    ($\lambda$-convexity \cite{Hamdy-Scheuer-2025}). Let $\lambda>0$. A set $\Omega\subset\mathbb{R}^{n+1}$ is called $\lambda$-convex if for every point $p\in\partial\Omega$, there exists a neighborhood of $p$ in $ \partial\Omega$ that lies on the same side as the mean curvature vector of a complete, totally umbilic hypersurface of curvature $\lambda$ that touches $\partial\Omega$ at $p$. A $\lambda$-convex body is a compact, $\lambda$-convex set with nonempty interior.
  \end{definition} \vspace{-0.5\baselineskip}
  For $\lambda$-convex bodies in low dimensions, the $\lambda$-convex lens (the intersection of two balls of radius $\lambda^{-1}$) has been shown to be the area maximiser. This was proved by Drach--Tatarko \cite{Drach-Tatarko-2023} in $\mathbb{R}^3$ and by Borisenko--Drach \cite{Borisenko-Drach-2014} in $\mathbb{R}^2$. However, the reverse isoperimetric problem for $\lambda$-convex bodies remains largely open and challenging in dimensions $n \ge 4$.
   Dual to $\lambda$-convexity, Chernov--Drach--Tatarko \cite{Chernov-Drach-Tatarko-2019} introduced the notion of $\lambda$-concave bodies: convex sets whose boundary principal curvatures $\kappa_i$ satisfy $0 \le \kappa_i \le \lambda$ for $1 \le i \le n$. For these bodies, the same authors completely solved the reverse isoperimetric problem in all dimensions. They proved that the convex hull of two balls of radius $\lambda^{-1}$ is the unique volume minimiser among all $\lambda$-concave bodies with fixed surface area.
   
   We are greatly interested in $\lambda$-convex bodies. This paper studies closed, $\lambda$-convex hypersurfaces in $\mathbb{R}^{n+1}$, which are the boundaries of $\lambda  $-convex bodies. A smooth hypersurface $\Sigma\subset\mathbb{R}^{n+1}$ is called strictly $\lambda$-convex, if at every point of $\Sigma$ the smallest principal curvature of $\Sigma$ is greater than $\lambda$. For a star-shaped hypersurface $\Sigma \subset \mathbb{R}^{n+1}$, let $\mathcal{W}$ be its Weingarten matrix. The eigenvalues of $\mathcal{W}$ give the principal curvatures $\kappa=(\kappa_1,\dots,\kappa_n)$. The $\lambda$-shifted principal curvatures are defined by
    \begin{equation*}
      \tilde{\kappa}=\kappa-\lambda(1,\dots,1),
    \end{equation*}
    which are the eigenvalues of $\mathcal{W}-\lambda I$. Here $I$ is the identity matrix. Consequently, strict $\lambda  $-convexity of $\Sigma$ is equivalent to the positive definiteness of $  \mathcal{W}-\lambda I$.
   
   In this paper, we study the problem of prescribed $\lambda$-shifted Weingarten curvatures which seeks to find a strictly $\lambda$-convex hypersurface $\Sigma\subset\mathbb{R}^{n+1}$ satisfying
   \begin{equation}\label{Eq}
    \sigma_k\left(\mathcal{W}-\lambda I\right)=f(X),\quad\forall X\in \Sigma,
   \end{equation}
   where $\sigma_k$ is the $k$-th elementary symmetric function and $f $ is a given function. Since $\sigma_k\left(\mathcal{W}-\lambda I\right)=\sum_{i=0}^{k}(-\lambda)^{k-i}C_{n-i}^{n-k}\sigma_i(\mathcal{W})$,
   the problem \eqref{Eq} can be regarded as the problem of prescribing a linear combination of the Weingarten curvatures, where $C_{n-i}^{n-k}=\frac{(n-i)!}{(n-k)!(k-i)!}$ are the binomial coefficients.

 %$\lambda$-convex bodies can also be defined in hyperbolic space $\mathbb{H}^{n+1}$. 
 When $\lambda=1$, the problem \eqref{Eq} has received extensive study in $\mathbb{H}^{n+1}$. A particularly important class of $\lambda$-convex bodies in $\mathbb{H}^{n+1}$ is that of h-convex bodies, corresponding to $\lambda = 1$. Their boundaries are known as h-convex hypersurfaces. 
 Andrews--Chen--Wei \cite{Andrews-Chen-Wei-2021} introduced the shifted Weingarten matrix $\mathcal{W} - I$ for a hypersurface $\Sigma \subset \mathbb{H}^{n+1}$, noting that $\Sigma$ is h-convex if and only if $\mathcal{W} - I$ is positive definite. They further defined the shifted principal curvatures by $\bar{\kappa} = \kappa - (1, \dots, 1)$, which are the eigenvalues of $\mathcal{W} - I$.
       Building on these concepts, they used the $k$-th shifted mean curvature to define the modified quermassintegrals, and the corresponding Alexandrov--Fenchel type inequalities have been proved in \cite{Andrews-Chen-Wei-2021,Hu-Li-Wei-2022} by using shifted curvature flow in hyperbolic space.
   Subsequently, the prescribed shifted curvature problem has attracted considerable attention. For example, Chen--Tu--Xiao \cite{Chen-Tu-Xiao-2021} and Tu \cite{Tu-2021} solved the prescribed shifted Gauss curvature problem in $\mathbb{H}^{n+1}$. Ji \cite{Ji-2025} studied a class of prescribed shifted curvature problems for h-convex hypersurfaces in $\mathbb{H}^{n+1}$. Liu--Xue \cite{Liu-Xue-2026} proved curvature estimates of h-convex hypersurfaces for prescribed shifted Weingarten curvature equation in hyperbolic space. Xiao \cite{Xiao-Kang} obtained an existence result for prescribed shifted Weingarten curvature equation in $\mathbb{H}^{n+1}$.
   
   If $\mathcal{W}-I$ in \eqref{Eq} is replaced by $\mathcal{W}$, then \eqref{Eq} reduces to the classical prescribed Weingarten equation $\sigma_k(\mathcal{W})=f(X)$, which has been extensively studied over the past two decades.
In the case $k = 1$ (the mean curvature equation), related results were obtained by Bakelman–Kantor \cite{Ba1, Ba2} and Treibergs–Wei \cite{Tr}; for $k = n$ (the Gauss curvature case) by Oliker \cite{Ol}; and for general Weingarten curvature by works of Aleksandrov \cite{Al1}, Firey \cite{Fi}, and Caffarelli–Nirenberg–Spruck \cite{Ca}.
On Riemannian manifolds, several results have been established: for the unit sphere by Li–Oliker \cite{Li-Ol}; for space forms by Barbosa–Lira–Oliker \cite{Ba-Li}; for hyperbolic spaces by Jin–Li \cite{Jin}; for warped product manifolds by Andrade–Barbosa–Lira \cite{An}; and for Riemannian manifolds equipped with a global normal Gaussian coordinate system by Li–Sheng \cite{Li-Sh}.
   
   Let $\bar{g}$ denote the standard metric on $\mathbb{R}^{n+1}$, and let $\bar{\nabla}$ be its Levi--Civita connection.
The first result of this article is the following existence result for \eqref{Eq}.

\begin{theorem}\label{Theorem-existence-result}
  Let $n\geq2$, $\lambda>0$, $1\leq k\leq n-1$, $B_{\lambda^{-1}}=\{X\in\mathbb{R}^{n+1}\mid |X|<\lambda^{-1}\}$, and let $r_1$ and $r_2$ be constants satisfying
  \begin{equation*}
    0<r_1<\frac{1}{\lambda+1}<r_2<\frac{1}{\lambda}.
  \end{equation*}
  Assume $f \in C^{\infty}(B_{\lambda^{-1}}\setminus \{0\})$ is an even positive function that satisfies
  \begin{equation}\label{assumption-f-1}
    C_n^k(|X|^{-1}-\lambda)^k<f(X)\quad\text{for}\quad |X|\leq r_1,
    \quad
    C_n^k(|X|^{-1}-\lambda)^k>f(X)\quad\text{for}\quad |X|\geq r_2,
  \end{equation}
  and
  \begin{equation}\label{assumption-f-2}
    \operatorname{Hess}_{\bar{g}}
  f^{-\frac{1}{k}}\geq \left(\lambda|\bar{\nabla}f^{-\frac{1}{k}}|_{\bar{g}}\right)\bar{g}
  \quad\text{for}\quad r_1< |X| < r_2.
  \end{equation}
  Then there exists a strictly $\lambda$-convex, origin-symmetric, closed hypersurface $\Sigma\subset \{X\in\mathbb{R}^{n+1}\mid r_1<|X|<r_2\}$ satisfying equation \eqref{Eq}.
\end{theorem}

\begin{remark}
  When $k=n$, Theorem \ref{Theorem-existence-result} still holds, and in this case we do not require assumption \eqref{assumption-f-2}.
   %In the proof of Proposition \ref{rank}, assumption \eqref{assumption-f-2} is necessary. Proposition \ref{rank} is a constant rank theorem, which is important for proving the existence of solutions using degree theory.
\end{remark}
\begin{remark}
  Functions satisfying assumptions \eqref{assumption-f-1} and \eqref{assumption-f-2} indeed exist. For instance,
  for any $\beta\in(k,+\infty)$, the function $f(X)=C_n^k(|X|^{-1}-\lambda)^{\beta}$ for $X\in B_{\lambda^{-1}}\setminus \{0\}$ meets both \eqref{assumption-f-1} and \eqref{assumption-f-2}.
\end{remark}
\begin{remark}
 In the classical prescribed Weingarten curvature problem, there is no origin-symmetry restriction on the hypersurface. The origin-symmetry of the hypersurface in Theorem \ref{Theorem-existence-result} is employed to ensure that the assumption \eqref{assumption-f-1} yields $r_2$ as a $C^0$ upper bound. Therefore, the following problem arises naturally.
\end{remark}
  \begin{Problem}\label{problme-I}
   Let $f \in C^{\infty}(B_{\lambda^{-1}}\setminus \{0\})$ be a positive function satisfying \eqref{assumption-f-1} and \eqref{assumption-f-2}. Does there exist a strictly $\lambda$-convex, closed hypersurface $\Sigma \subset \{ X \in \mathbb{R}^{n+1} \mid r_1 < |X| < r_2 \}$ that satisfies equation \eqref{Eq}? 
   \end{Problem}
   
   %Since Problem \ref{problme-I} reduces to the classical (and solved) prescribed Weingarten curvature problem when $\lambda = 0$ \cite{Ol}, it is natural to conjecture that it also holds for $\lambda > 0$, which remains an open case.
   
   Theorem \ref{Theorem-existence-result} focuses on the geometry and analysis related to the $\lambda$-shifted curvature $\tilde{\kappa}=\kappa-\lambda(1,\dots,1)$ for $   \lambda>0$. It is noteworthy that results for $\lambda<0$ also exist in the literature. For example, in $ \mathbb{R}^{n+1}$, Hu--Ivaki \cite{Hu-Ivaki-2024} introduced $(\alpha,k) $-convex hypersurfaces and the shifted curvature $ \hat{\kappa}=\kappa+\alpha(1,\dots,1)$, where $\alpha>0$. They then studied the corresponding inverse curvature flow and obtained new Alexandrov--Fenchel type inequalities for non-convex domains.

The second result of this paper is to establish the curvature estimates for strictly $\lambda$-convex solutions of the following prescribed $\lambda$-shifted Weingarten curvature equation:
\begin{equation}\label{Eq-nu}
    \sigma_k\left(\mathcal{W}-\lambda I\right)=\varphi(X,\nu(X)),\quad\forall X\in \Sigma.
\end{equation}
The following theorem gives our curvature estimates for such solutions.
\begin{theorem}\label{Estimate-Curvature}
  Assume $n\geq2$, $\lambda>0$, and $1\leq k\leq n$.
  Suppose $\Sigma=\{X(x)=\rho(x)x\mid x\in\mathbb{S}^n\}$ is a strictly $\lambda$-convex hypersurface satisfying equation \eqref{Eq-nu}. Let
  $\varphi\in C^2(\Gamma)$, where
  $\Gamma$ is an open neighborhood of the unit normal bundle of $\Sigma$ in $\mathbb{R}^{n+1}\times\mathbb{S}^n$. Then there exists a constant $C$ depending on $n$, $\lambda$, $k$, $\inf_{\mathbb{S}^n} \rho$, $\inf_{\Gamma} \varphi$, $\Vert \varphi\Vert_{C^2(\Gamma)}$, and $\Vert \rho\Vert_{C^1(\mathbb{S}^n)}$ such that
\begin{equation*}
\max_{X\in\Sigma}|\kappa_i(X)|\leq C,\quad1\leq i\leq n,
\end{equation*}
where $\kappa_i~(1\leq i\leq n)$  are the principal curvatures of $\Sigma$.
\end{theorem}

The classical prescribed Weingarten curvature equation, in its general form, is given by $\sigma_k(\mathcal{W})=\varphi(X,\nu(X))$, where $\varphi$ is a prescribed function. The curvature estimates are the key for this prescribed curvature equation. When $k=n$, curvature estimates in this case for general $\varphi(X,\nu)$ was due to Caffarelli--Nirenberg--Spruck \cite{Caffarelli-Nirenberg-Spruck-1984}. Ren--Wang \cite{Ren,Ren1} proved $C^2$ estimates for $k=n-1$ and $k=n-2$. When $2<k<n$, $C^2$ estimates were also proved for the problem of prescribing curvature measures in \cite{Guan12,Guan09}, where $\varphi=\langle X,\nu\rangle\tilde{\varphi}(X)$. When $k=2$, $C^2$ estimates were established by Guan--Ren--Wang \cite{Guan-Ren15}. Spruck--Xiao \cite{SX} extended the $2$-convex case to space forms and gave a simple proof for hypersurfaces in Euclidean space. When $k=1$, curvature estimates come from the theory of quasilinear PDEs. Ivochkina \cite{Iv1, Iv2} considered the Dirichlet problem of the above equation on domains in $\mathbb{R}^n$, and obtained $C^2$ estimates there under some extra conditions on the dependence of $\varphi$ on $\nu$. Guan--Ren--Wang \cite{Guan-Ren15} obtained global $C^2$ estimates for a closed convex hypersurface in Euclidean space. Chen--Li--Wang \cite{Chen-Li-Wang-2018} obtained curvatures estimates for the convex hypersurface in any warped product manifolds.

The organization of the paper is as follows. In Section \ref{Preliminaries}, we begin with some preliminary results. In Section \ref{proof-Estimate-Curvature}, Theorem \ref{Estimate-Curvature} is proved. In Section \ref{proof-Theorem-existence-result}, 
$C^0$, $C^1$, $C^2$ estimates and the constant rank theorem are established,
and Theorem \ref{Theorem-existence-result} is proved using degree theory.

\section{Preliminaries}\label{Preliminaries}

\subsection{Hypersurfaces in $\mathbb{R}^{n+1}$}

In this subsection, we present some formulas for star-shaped hypersurfaces in $ \mathbb{R}^{n+1}$. For related details, we refer to \cite{Chen-Li-Wang-2018}.

The $(n+1)$-dimensional Euclidean space $(\mathbb{R}^{n+1},\bar{g})$ can be expressed as a warped product manifold $(0,+\infty)\times\mathbb{S}^n$ with the metric
\begin{equation*}
  \bar{g}=dr^2+r^2\sigma,
\end{equation*}
where $r$ is the distance from a fixed point $o\in\mathbb{R}^{n+1}$ and $\sigma$ is the standard metric on the unit sphere $\mathbb{S}^n$. The Levi-Civita connection of $\sigma$ in $\mathbb{S}^n$ will be denoted $D$. Let $\{e_1,\dots,e_n\}$ be an orthonormal frame field in $\mathbb{S}^n$ and let $\{\theta^1,\dots,\theta^n\}$ be the associated dual frame.
 Given a differentiable function $\rho:\mathbb{S}^n\to (0,\infty)$, its graph is defined by the hypersurface
\begin{equation}
  \Sigma=\{X(x)=\rho(x)x\mid x\in\mathbb{S}^n\}
\end{equation}
whose tangent space is spanned at each point by the vectors
\begin{equation}
  X_i=e_i+\rho_i\partial_r,\quad 1\leq i\leq n,
\end{equation}
where $\rho_i$ are the components of the differential $d\rho=\rho_i\theta^i$ and $\partial_r$ is the dual vector field to $dr$. Let
\begin{equation*}
  u=\ln \rho,\quad v=\sqrt{1+|Du|^2},
\end{equation*}
where $|Du|^2=\langle Du, Du \rangle_\sigma$.
 The induced metric on $\Sigma$ is
\begin{equation*}
  g_{ij}=\rho_i\rho_j+\rho^2\delta_{ij}=\rho^2(u_iu_j+\delta_{ij})
\end{equation*}
with the inverse
\begin{equation*}
  g^{ij}=\rho^{-2}(\delta_{ij}-\frac{u_i u_j}{v^2}),
\end{equation*}
where $u_i$ are the components of the differential $du=u_i\theta^i$.
The outward unit normal vector of $\Sigma$ is given by
\begin{equation*}
  \nu
  =\frac{1}{v}\left(\partial_r-\sum_{i=1}^{n}\frac{\rho_i}{\rho^2}e_i\right).
\end{equation*}
The second fundamental form of $\Sigma\subset \mathbb{R}^{n+1}$ is
\begin{equation*}
  h_{ij}=-\langle \bar{\nabla}_{X_i}X_j,\nu\rangle_{\bar{g}}
  =\frac{\rho}{v}(u_iu_j+\delta_{ij}-u_{ij}),
\end{equation*}
where $u_{ij}$ are the components of the Hessian $D^2 u$ of $u$ in $\mathbb{S}^n$. Let $h_j^i=g^{is}h_{sj}$. Then
\begin{equation}\label{II-h-i-j}
  h_j^i=\frac{1}{\rho v}\left(\delta_{ij}-\sum_{s=1}^{n}(\delta_{is}
  -\frac{u_i u_s}{v^2}) u_{sj} \right).
\end{equation}

Let $\{E_1,\dots,E_n\}$ be a local orthonormal frame in some open set of $\Sigma$. The Levi-Civita connection of $g$ will be denoted $\nabla$.
The following fundamental formulas are well known for hypersurfaces in $\mathbb{R}^{n+1}$ (see \cite{Guan-Lin-Ma-2006}):
\begin{equation}\label{Codazzi-formula}
  h_{ijk}=h_{ikj},
\end{equation}
\begin{equation}\label{Derivative-commutation-formula}
  h_{ijkl}=h_{klij}+(h_{mj}h_{il}-h_{ml}h_{ij})h_{mk}
  +(h_{mj}h_{kl}-h_{ml}h_{kj})h_{mi}.
\end{equation}

\begin{lemma}\label{Bound}
  Assume that $\lambda>0$ and $n\geq 2$. If $\Sigma=\{\rho(x)x\mid x\in\mathbb{S}^n\}\subset\mathbb{R}^{n+1}$ is a strictly $\lambda$-convex, origin-symmetric hypersurface, then
  \begin{equation*}
    \max_{\mathbb{S}^n}\rho<\lambda^{-1}.
  \end{equation*}
\end{lemma}
\begin{proof}
  Let $K$ be the convex body bounded by $\Sigma$, and let
  \begin{equation*}
    h_K (\xi)=\sup_{X\in K}\langle X,\xi\rangle,\quad\text{for}\quad \xi\in\mathbb{S}^n.
  \end{equation*}
  Let $G:\Sigma\to\mathbb{S}^n$ be the Gauss map, which assigns to each point $X \in \Sigma$ the unit outer normal vector of $K$ at $X$.
  It follows from (2.49) in \cite{Schneider-2014} that the eigenvalues of $\sigma^{-1}(D^2h_K+h_K \sigma )$ at $\xi\in\mathbb{S}^n$ are
  \begin{equation*}
    \kappa_i^{-1}(G^{-1}(\xi)),\quad 1\leq i\leq n.
  \end{equation*}
  Here $\sigma$ is the standard metric of the unit sphere $\mathbb{S}^n$.
  Note that $\kappa_i>\lambda$. Therefore,
  \begin{equation}\label{Ineq-h-K}
    D^2 h_K+h_K \sigma<\lambda^{-1}\sigma.
  \end{equation}
  Let $\xi$ be an arbitrary point on $\mathbb{S}^n$. Let $\gamma(t)$ be the geodesic on $\mathbb{S}^n$ connecting $\xi$ and $-\xi$, where $t$ is its arc length parameter and
\begin{equation*}
\gamma(0)=\xi,\quad\gamma(\pi)=-\xi.
\end{equation*}
Let $\alpha(t)=h_K(\gamma(t))$. By \eqref{Ineq-h-K}, we obtain
\begin{equation*}
  \alpha''(t)+\alpha(t)<\lambda^{-1}\quad\text{for}\quad t\in[0,\pi].
\end{equation*}
For $0\leq t\leq \pi$, let
\begin{equation*}
  w_1(t)=\alpha(t)-(\alpha(0)-\lambda^{-1})\cos t-\alpha'(0)\sin t-\lambda^{-1},
\end{equation*}
and let
\begin{equation*}
  w_2(t)=\int_{0}^{t}\sin(t-s)[\alpha''(s)+\alpha(s)-\lambda^{-1}]ds.
\end{equation*}
Then $w_1$ and $w_2$ are solutions to the ordinary differential equation
\begin{equation}\label{ODE-w}
  \begin{cases}
  w''(t)+w(t)=\alpha''(t)+\alpha(t)-\lambda^{-1},\quad 0\leq t\leq \pi, \\
  w(0)=w'(0)=0.
  \end{cases}
\end{equation}
Since the solution to \eqref{ODE-w} is unique, we have $w_1 = w_2$, which implies that
\begin{equation}\label{w1-pi}
  w_1(\pi)=w_2(\pi)=\int_{0}^{\pi}
  \sin(\pi-s)[\alpha''(s)+\alpha(s)-\lambda^{-1}]ds<0.
\end{equation}
It follows from the origin-symmetry of $\Sigma$ and \eqref{w1-pi} that
  \begin{equation}\label{Ineq-h-K-xi}
    2h_K(\xi)-2\lambda^{-1}=w_1(\pi)<0\quad\text{for all}\quad\xi\in\mathbb{S}^n.
  \end{equation}
  Then for any $\xi\in\mathbb{S}^n$, we conclude that
  \begin{equation*}
    \rho(\xi)=\langle \rho(\xi)\xi, \xi\rangle\leq h_K(\xi)<\lambda^{-1},
  \end{equation*}
  which implies $\max_{\mathbb{S}^n}\rho< \lambda^{-1}$.
  \end{proof}
  
\subsection{Elementary symmetric functions}

We now collect some definitions and some basic properties of elementary symmetric functions, see for instance in \cite{SIYUAN LU}.
\begin{definition}
    For any $k=1,\dots,n$, we set
    \begin{equation*}
        \sigma_k(\mu)=\sum_{i_1< i_2<\cdots< i_k}\mu_{i_1}\mu_{i_2}\cdots\mu_{i_k},\quad\forall~ \mu=(\mu_1,\dots,\mu_n)\in \mathbb{R}^n.
    \end{equation*}
    For $k>n$ or $k<0$, we set $\sigma_k(\mu)=0$, and let $\sigma_0(\mu)=1$.
\end{definition}
We denote by $\sigma_k(\mu|i)$ the symmetric function with $\mu_i=0$. 
%and $\sigma_k(\lambda|ij)$ the symmetric function with $\lambda_i=\lambda_j=0$.
%\begin{lemma}
 %   For any $ \lambda=(\lambda_1,\dots,\lambda_n)\in \mathbb{R}^n$, we have
%    \[
%    \sigma_k(\lambda)=\lambda_i\sigma_{k-1}(\lambda|i)+\sigma_k(\lambda|i),~\sum_i\sigma_k(\lambda|i)=(n-k)\sigma_k(\lambda),~\sum_i\lambda_i\sigma_{k-1}(\lambda|i)=k\sigma_k(\lambda).
 %   \]
%\end{lemma}
The G\aa rding's cone is defined as
\begin{equation*}
    \Gamma_k=\{\mu\in\mathbb{R}^n\mid\sigma_i(\mu)>0,~\forall ~ 1\leq i\leq k\}.
\end{equation*}
For convenience, we use $ \sigma_k(A) $ to denote $ \sigma_k(\mu(A)) $, where $\mu(A)$ are the eigenvalues of the matrix $A$.
\begin{lemma}\label{two}
\cite{SIYUAN LU} Let $\mu=(\mu_1,\dots,\mu_n)\in\Gamma_k$ with $\mu_1\geq\cdots\geq\mu_n$, we have
\begin{eqnarray*}
\sum_i\mu_i^2\sigma_{k-1}(\mu|i)
\geq\frac{k}{n}\sigma_1(\mu)\sigma_k(\mu).
\end{eqnarray*}
\end{lemma}
\begin{lemma}\label{C^2-2}
\cite{SIYUAN LU} Let $\mu=(\mu_1,\dots,\mu_n)\in\Gamma_k$ with $\mu_1\geq\cdots\geq\mu_n$ and  $1\leq l<k$. For any $\epsilon,\delta,\delta_0\in(0,1)$, there exists a constant $\delta'>0$ depending only on $\epsilon,\delta,\delta_0,n,k$ and $l$ such that if $\mu_l\geq\delta\mu_1$ and $\mu_{l+1}\leq\delta'\mu_1$, then we have
\begin{equation}\label{concave-Ineq}
-\sum_{p\neq q}\frac{\sigma_k^{pp,qq}(\mu)\xi_p\xi_q}{\sigma_k(\mu)}+
\frac{\big(\Sigma_i\sigma_k^{ii}(\mu)\xi_i\big)^2}{\sigma_k^2(\mu)}
\geq(1-\epsilon)\frac{\xi_1^2}{\mu_1^2}
-\delta_0\sum_{i>l}\frac{\sigma_k^{ii}(\mu)\xi_i^2}
{\mu_1\sigma_k(\mu)},
\end{equation}
where $\xi=(\xi_1,\dots,\xi_n)$ is an arbitrary vector in $\mathbb{R}^n$.
\end{lemma}

\section{Proof of Theorem \ref{Estimate-Curvature}}\label{proof-Estimate-Curvature}

Since the case when $ k = 1$ has already been solved, we only need to consider $ k \geq 2$.
We define
\begin{equation*}
Q=\ln{\kappa_1}-N\ln\langle X,\nu\rangle,
\end{equation*}
where $\kappa_1$ is the largest principal curvature and $N$ is a large constant to be determined later.
Assume $Q$ achieves maximum at point $X_0$. We may choose a local orthonormal frame $\{E_1,\dots,E_n\}$ around $X_0$ such that $h_{ij}(X_0)=\kappa_i \delta_{ij}$ and $\nabla_{E_i}E_j(X_0)=0$. Without loss of generality, we may assume $\kappa_1$ has multiplicity $m$, i.e.,
\begin{equation*}
\kappa_1=\cdots=\kappa_m>\kappa_{m+1}\geq\cdots\geq\kappa_n.
\end{equation*}
By Lemma $5$ in \cite{SKP2017}, at $X_0$, we have
\begin{equation}\label{ABC}
\delta_{sl}\cdot\kappa_{1i}=h_{sli},\quad 1\leq s,l\leq m,
\end{equation}
\begin{equation}\label{tongpei}
\kappa_{1ii}\geq h_{11ii}+2\sum_{p>m}\frac{h_{1pi}^2}{\kappa_1-\kappa_p},
\end{equation}
in the viscosity sense. Next,  the calculation is performed at point $X_0$.
Using (\ref{ABC}) and (\ref{tongpei}), we obtain
\begin{equation}\label{one}
0=\frac{h_{11i}}{\kappa_1}-N\frac{\langle X,\nu\rangle_i}{\langle X,\nu\rangle},
\end{equation}
\begin{equation}\label{123}\begin{split}
0&\geq\frac{\kappa_{1ii}}{\kappa_1}-\frac{\kappa_{1i}^2}{\kappa_1^2}
-N\frac{\langle X,\nu\rangle_{ii}}{\langle X,\nu\rangle}+N\frac{\langle X,\nu\rangle_i^2}{\langle X,\nu\rangle^2}\\
&\geq\frac{h_{11ii}}{\kappa_1}+2\sum_{p>m}
\frac{h_{1pi}^2}{\kappa_1(\kappa_1-\kappa_p)}
-\frac{h_{11i}^2}{\kappa_1^2}-N\frac{\langle X,\nu\rangle_{ii}}{\langle X,\nu\rangle},
%+N\frac{\langle X,\nu\rangle_i^2}{\langle X,\nu\rangle^2},
\end{split}\end{equation}
in the viscosity sense.
By \eqref{Derivative-commutation-formula},
\begin{equation}\label{injection}
h_{11ii}=h_{ii11}+h_{11}^2h_{ii}-h_{ii}^2h_{11}.
\end{equation}
Inserting (\ref{injection}) into (\ref{123}), we have
\begin{equation}\label{xiugai}
0\geq\frac{h_{ii11}}{\kappa_1}+\kappa_1\kappa_i
-\kappa_i^2+2\sum_{p>m}
\frac{h_{1pi}^2}{\kappa_1(\kappa_1-\kappa_p)}
-\frac{h_{11i}^2}{\kappa_1^2}-N\frac{\langle X,\nu\rangle_{ii}}{\langle X,\nu\rangle}.
%+N\frac{\langle X,\nu\rangle_i^2}{\langle X,\nu\rangle^2}.
\end{equation}
Define
\begin{equation*}
  F=\sigma_k(\mathcal{W}-\lambda I),\quad
  F^{ij}=\frac{\partial\sigma_k(\mathcal{W}-\lambda I)}{\partial (h^i_j-\lambda\delta^i_j)},\quad F^{ij,pq}=
  \frac{\partial^2\sigma_k(\mathcal{W}-\lambda I)}{\partial (h^i_j-\lambda\delta^i_j)\partial (h^p_q-\lambda\delta^p_q)}.
\end{equation*}
From (\ref{xiugai}) and the fact that $F^{ii}h_{ii}=k\varphi+\lambda\sum_i F^{ii}$, we derive
\begin{equation}\label{hahaha}
0\geq\frac{F^{ii}h_{ii11}}{\kappa_1}
+\kappa_1\lambda\sum_iF^{ii}
-F^{ii}\kappa_i^2
+2\sum_{p>m}\frac{F^{ii}h_{1pi}^2}{\kappa_1(\kappa_1-\kappa_p)}
 -\frac{F^{ii}h_{11i}^2}{\kappa_1^2}
-N\frac{F^{ii}\langle X,\nu\rangle_{ii}}{\langle X,\nu\rangle}.
\end{equation}
A direct calculation shows that
\begin{equation}\label{surjective}
-N\frac{F^{ii}\langle X,\nu\rangle_{ii}}{\langle X,\nu\rangle}
=-\frac{N(k\varphi+\lambda\sum_i F^{ii})}{\langle X,\nu\rangle}
-\frac{N}{\langle X,\nu\rangle}\sum_j F^{ii}h_{iij}\langle X,E_j\rangle+N F^{ii}\kappa_i^2.
\end{equation}
%It follows from \eqref{surjective} and \eqref{hahaha} that
%\begin{equation}\label{C2-neq-I}
  %\begin{split}
  %0&\geq \frac{\sigma_k^{ii}h_{ii11}}{\kappa_1}
  %+2\sum_{p>m}\frac{\sigma_k^{ii}h_{1pi}^2}{\kappa_1(\kappa_1-\kappa_p)}
  %-\frac{\sigma_k^{ii}h_{11i}^2}{\kappa_1^2}+(N-1)\sigma_k^{ii}\kappa_i^2 \\
  %&\quad+\lambda(\kappa_1-N\langle X,\nu\rangle^{-1})\sum_i\sigma_k^{ii}
  %-Nk\varphi\langle X,\nu\rangle^{-1}\\
  %&\quad-N\langle X,\nu\rangle^{-1}\sum_j\sigma_k^{ii}h_{iij}\langle X,E_j\rangle.
  %\end{split}
%\end{equation}
Differentiating equation \eqref{Eq-nu} twice, we have
\begin{equation}\label{first-order-derivative}
  F^{ii}h_{iij}=h_{jj}(d_{\nu}\varphi)(E_j)
+(d_X\varphi)(\bar{\nabla}_{E_j}X),
\end{equation}
\begin{equation}\label{bijection}\begin{split}
 F^{ii}h_{ii11}+F^{pq,rs}h_{pq1}h_{rs1}
&=\left(\sum_ph_{p1}(d_{\nu}\varphi)(E_p)
+(d_X\varphi)(\bar{\nabla}_{E_1}X) \right)_1\\
&\geq\sum_ph_{p11}(d_{\nu}\varphi)(E_p)-C\kappa_1^2
-C\kappa_1-C,
\end{split}\end{equation}
where $C$ is a constant depending on $\Vert \varphi \Vert_{C^2(\Gamma)}$.
Substituting \eqref{surjective} and \eqref{bijection} into \eqref{hahaha}, we get
\begin{equation}\label{C2-neq-II}
  \begin{split}
  0&\geq -\frac{F^{pq,rs}h_{pq1}h_{rs1}}{\kappa_1}
  +2\sum_{p>m}\frac{F^{ii}h_{1pi}^2}{\kappa_1(\kappa_1-\kappa_p)}
  -\frac{F^{ii}h_{11i}^2}{\kappa_1^2}+(N-1)F^{ii}\kappa_i^2 \\
  &\quad+\lambda(\kappa_1-N\langle X,\nu\rangle^{-1})\sum_iF^{ii}
  -Nk\varphi\langle X,\nu\rangle^{-1}-C\kappa_1-C\\
  &\quad-N\langle X,\nu\rangle^{-1}\sum_jF^{ii}h_{iij}\langle X,E_j\rangle
  +\sum_p\frac{h_{p11}}{\kappa_1}(d_{\nu}\varphi)(E_p).
  \end{split}
\end{equation}
It follows from \eqref{one} and \eqref{first-order-derivative} that
\begin{equation}\label{C2-neq-III}
\begin{split}
&\quad-N\langle X,\nu\rangle^{-1}\sum_jF^{ii}h_{iij}\langle X,E_j\rangle
  +\sum_p\frac{h_{p11}}{\kappa_1}(d_{\nu}\varphi)(E_p)\\
%&=-N\langle X,\nu\rangle^{-1}\sum_j\left(h_{jj}(d_{\nu}\varphi)(\overline{e}_j)+(d_X\varphi)
%(\nabla_{\overline{e}_j}X) \right)\langle X,E_j\rangle\\
%&\quad+\sum_p N\langle X,\nu\rangle^{-1}\langle X,\nu\rangle_p(d_{\nu}\varphi)(\overline{e}_p)\\
&=-N\langle X,\nu\rangle^{-1}\sum_j \langle X,E_j\rangle (d_X\varphi)
(\bar{\nabla}_{E_j}X) 
\geq-CN,
\end{split}
\end{equation}
where $C$ is a constant depending on $\inf_{\mathbb{S}^n}\rho$, $\Vert \rho\Vert_{C^1(\mathbb{S}^n)}$, and $\Vert \varphi \Vert_{C^1(\Gamma)}$.
For convenience, in the subsequent proof, we will consistently use $C$ to denote any constant that depends on $n$, $\lambda$, $k$, $\inf_{\mathbb{S}^n} \rho$, $\inf_{\Gamma} \varphi$, $\Vert \varphi\Vert_{C^2(\Gamma)}$, and $\Vert \rho\Vert_{C^1(\mathbb{S}^n)}$.

%From \eqref{C2-neq-II} and \eqref{C2-neq-III}, we obtain
%\begin{equation*}
  %\begin{split}
  %0&\geq -\frac{\sigma_k^{pq,rs}h_{pq1}h_{rs1}}{\kappa_1}
  %+2\sum_{p>m}\frac{\sigma_k^{ii}h_{1pi}^2}{\kappa_1(\kappa_1-\kappa_p)}
  %-\frac{\sigma_k^{ii}h_{11i}^2}{\kappa_1^2}+(N-1)\sigma_k^{ii}\kappa_i^2 \\
  %&\quad+\lambda(\kappa_1-N\langle X,\nu\rangle^{-1})\sum_i\sigma_k^{ii}
  %-C\kappa_1-C-CN.
  %\end{split}
%\end{equation*}
Note that
\begin{equation}\label{C2-Calculation-I}
-F^{pq,rs}h_{pq1}h_{rs1}=-\sum_{p\neq q}F^{pp,qq}h_{pp1}h_{qq1}+\sum_{p\neq q}F^{pp,qq}h_{pq1}^2.
\end{equation}
It follows from \eqref{C2-neq-II}-\eqref{C2-Calculation-I} that
\begin{equation}\label{C2-neq-IV}
\begin{split}
0&\geq-\sum_{p\neq q}\frac{F^{pp,qq}h_{pp1}h_{qq1}}{\kappa_1}+\sum_{p\neq q}\frac{F^{pp,qq}h_{pq1}^2}{\kappa_1}
+2\sum_{p>m}\frac{F^{ii}h_{1pi}^2}{\kappa_1(\kappa_1-\kappa_p)}
  -\frac{F^{ii}h_{11i}^2}{\kappa_1^2}\\
&\quad+(N-1)F^{ii}\kappa_i^2+\lambda(\kappa_1-N\langle X,\nu\rangle^{-1})\sum_iF^{ii}
  -C\kappa_1-C-CN.
\end{split}
\end{equation}
We know
\begin{equation}\label{C2-neq-IV-1}
\sum_{p\neq q}\frac{F^{pp,qq}h_{pq1}^2}{\kappa_1}\geq 2\sum_{i>m}\frac{F^{11,ii}h_{11i}^2}{\kappa_1}
=2\sum_{i>m}\frac{(F^{ii}-F^{11})h_{11i}^2}
{\kappa_1(\kappa_1-\kappa_i)}.
\end{equation}
On the other hand
\begin{equation}\label{C2-neq-IV-2}
2\sum_{p>m}\frac{F^{ii}h_{1pi}^2}{\kappa_1(\kappa_1-\kappa_p)}
\geq 2\sum_{i>m}\frac{F^{ii}h_{ii1}^2}{\kappa_1(\kappa_1-\kappa_i)}
+2\sum_{i>m}\frac{F^{11}h_{11i}^2}{\kappa_1(\kappa_1-\kappa_i)}.
\end{equation}
By \eqref{ABC},
\begin{eqnarray}\label{C2-neq-IV-3}
h_{11i}=h_{1i1}=\delta_{1i}\cdot\kappa_{11}=0,\quad 1<i\leq m.
\end{eqnarray}
Substituting \eqref{C2-neq-IV-1}-\eqref{C2-neq-IV-3} into \eqref{C2-neq-IV}, we have
\begin{equation}\label{honglou}
\begin{split}
0
%&\geq-\sum_{p\neq q}\frac{\sigma_k^{pp,qq}h_{pp1}h_{qq1}}{\kappa_1}
%+\sum_{i>m}\frac{(\kappa_1+\kappa_i)
%\sigma_k^{ii}h_{11i}^2}{\kappa_1^2(\kappa_1-\kappa_i)}
%+2\sum_{i>m}\frac{\sigma_k^{ii}h_{ii1}^2}{\kappa_1(\kappa_1-\kappa_i)}\\
%%+(N-1)\sigma_k^{ii}\kappa_i^2+\lambda(\kappa_1-N\langle X,\nu\rangle^{-1})\sum_i\sigma_k^{ii}
%  -C\kappa_1-C-CN\\
&\geq -\sum_{p\neq q}\frac{F^{pp,qq}h_{pp1}h_{qq1}}{\kappa_1}
+2\sum_{i>m}\frac{F^{ii}h_{ii1}^2}{\kappa_1(\kappa_1-\kappa_i)}
-\frac{F^{11}h_{111}^2}{\kappa_1^2}
+(N-1)F^{ii}\kappa_i^2 \\
&\quad +\lambda(\kappa_1-N\langle X,\nu\rangle^{-1})\sum_iF^{ii}
  -C\kappa_1-C-CN.
\end{split}
\end{equation}
Let $\tilde{\kappa}=(\tilde{\kappa}_1,\dots,\tilde{\kappa}_n)$, and let $\tilde{\kappa}_i=\kappa_i-\lambda$ for $1\leq i\leq n$.
We will now use Lemma \ref{C^2-2} to take care of the term $-\frac{F^{11}h_{111}^2}{\kappa_1^2}$.

\noindent\textbf{Case 1:} There exists $m\leq l<k$ such that $\widetilde{\kappa}_l\geq\delta\widetilde{\kappa}_1$ and $\widetilde{\kappa}_{l+1}\leq\delta'\widetilde{\kappa}_1$, where we have chosen $\delta_0=\frac12$ and $\epsilon$ is a small constant to be determined later.
According to Lemma \ref{C^2-2}, we obtain
\begin{eqnarray}\label{sanguo}
-\sum_{p\neq q}F^{pp,qq}h_{pp1}h_{qq1}
+\frac{(F^{ii}h_{ii1})^2}{F}
\geq (1-\epsilon)\frac{F h_{111}^2}{(\kappa_1-\lambda)^2}
-\frac{1}{2}\sum_{i>l}\frac{F^{ii}h_{ii1}^2}{\kappa_1-\lambda}.
\end{eqnarray}
Note that
\begin{equation}\label{shuihu}
2\sum_{i>m}\frac{F^{ii}h_{ii1}^2}
{\kappa_1(\kappa_1-\kappa_i)}
-\frac{1}{2}\sum_{i>l}\frac{F^{ii}h_{ii1}^2}
{\kappa_1(\kappa_1-\lambda)}
\geq \sum_{i>l}\left(\frac{2F^{ii}h_{ii1}^2}{\kappa_1(\kappa_1-\kappa_i)}
-\frac{1}{2}\frac{F^{ii}h_{ii1}^2}
{\kappa_1(\kappa_1-\lambda)}\right)
\geq 0.\end{equation}
Plugging (\ref{sanguo}) and (\ref{shuihu}) into (\ref{honglou}), we get
\begin{equation}\label{C2-neq-V}
  \begin{split}
  0&\geq-\frac{\varphi_1^2}{\kappa_1\varphi}
+(1-\epsilon)\frac{F h_{111}^2}{\kappa_1(\kappa_1-\lambda)^2}
-\frac{F^{11}h_{111}^2}{\kappa_1^2}+(N-1)F^{ii}\kappa_i^2\\
&\quad+\lambda(\kappa_1-N\langle X,\nu\rangle^{-1})\sum_iF^{ii}
  -C\kappa_1-C-CN.
  \end{split}
\end{equation}
By \eqref{one},
\begin{equation}\label{C2-neq-V-1}
\begin{split}
   \frac{(1-\epsilon)F h_{111}^2}{\kappa_1(\kappa_1-\lambda)^2}
-\frac{F^{11}h_{111}^2}{\kappa_1^2}
&\geq \frac{(1-\epsilon)F^{11}h_{111}^2}
{\kappa_1(\kappa_1-\lambda)}-\frac{F^{11}h_{111}^2}{\kappa_1^2}\\
&\geq \frac{-\epsilon F^{11}
h_{111}^2}{\kappa_1(\kappa_1-\lambda)} 
\geq -C\epsilon N^2F^{11}\widetilde{\kappa}_1^2,
\end{split}
\end{equation}
where we assume that $ \kappa_1>2\lambda $.
%\begin{equation}
  %\begin{split}
  %&\quad (1-\epsilon)\frac{F h_{111}^2}{\kappa_1(\kappa_1-\lambda)^2}
%-\frac{F^{11}h_{111}^2}{\kappa_1^2}\\
%&=(1-\epsilon)\frac{\sigma_k^{11}h_{111}^2}
%{\kappa_1(\kappa_1-\lambda)}
%+(1-\epsilon)\frac{\sigma_k(\widetilde{\kappa}|1)
%h_{111}^2}{\kappa_1(\kappa_1-\lambda)^2}
%-\frac{\sigma_k^{11}h_{111}^2}{\kappa_1^2} \\
%&=\frac{\lambda-\epsilon\kappa_1}{\kappa_1^2
%(\kappa_1-\lambda)}\sigma_k^{11}
%h_{111}^2+(1-\epsilon)\frac{\sigma_k(\widetilde{\kappa}|1)
%h_{111}^2}{\kappa_1(\kappa_1-\lambda)^2}
%\geq \frac{-\epsilon}{\kappa_1(\kappa_1-\lambda)}\sigma_k^{11}
%h_{111}^2.
  %\end{split}
%\end{equation}
%According to \eqref{one}, we have
%\begin{equation}\label{mudan}
%\frac{-\epsilon}{\kappa_1(\kappa_1-\lambda)}\sigma_k^{11}h_{111}^2
%=\frac{-\epsilon}{\kappa_1(\kappa_1-\lambda)}
%\sigma_k^{11}N^2\frac{\langle X,E_1\rangle^2}{\langle X,\nu\rangle^2}\kappa_1^4
%\geq-C\epsilon N^2\sigma_k^{11}\widetilde{\kappa}_1^2,
%\end{equation}
%where we assume that $ \kappa_1>2\lambda $.
Then setting $\epsilon=N^{-2}$ and taking $N$ sufficiently large, we obtain
\begin{equation*}
  \begin{split}
  0&\geq-\frac{\varphi_1^2}{\kappa_1\varphi}
  -CF^{11}\widetilde{\kappa}_1^2
  +(N-1)F^{ii}\kappa_i^2 
  +\lambda(\kappa_1-N\langle X,\nu\rangle^{-1})\sum_iF^{ii}
  -C\kappa_1-C-CN \\
  &\geq-\frac{\varphi_1^2}{\kappa_1\varphi}
  +(N-C)F^{ii}\tilde{\kappa}_i^2
  +\lambda(\kappa_1-N\langle X,\nu\rangle^{-1})\sum_iF^{ii}-C\kappa_1-C-CN\\
  &\geq-\frac{\varphi_1^2}{\kappa_1\varphi}
  +(N-C)\frac{k}{n}\varphi\sigma_1(\tilde{\kappa})
  +\lambda(\kappa_1-N\langle X,\nu\rangle^{-1})\sum_iF^{ii}-C\kappa_1-C-CN
  \end{split}
\end{equation*}
from \eqref{C2-neq-V}, \eqref{C2-neq-V-1}, and Lemma \ref{two}. It follows that $\widetilde{\kappa}_1\leq C$. Hence $\kappa_1\leq C$.

\noindent\textbf{Case 2:} For each $2\leq l\leq k$, there exists $\delta_l>0$ such that $\tilde{\kappa}_l\geq \delta_l\tilde{\kappa}_1$.
In this case, we have
\begin{eqnarray*}
    \sigma_k(\tilde{\kappa})\geq \tilde{\kappa}_1\cdots\tilde{\kappa}_k
    \geq\delta_2\cdots\delta_k\tilde{\kappa}_1^k.
\end{eqnarray*}
It follows that $\tilde{\kappa}_1\leq C$. Therefore, $\kappa_1\leq C$.

This completes the proof of Theorem \ref{Estimate-Curvature}.

\section{Proof of Theorem \ref{Theorem-existence-result}}\label{proof-Theorem-existence-result}

\subsection{The a priori estimates}\label{estimates}
In order to prove Theorem \ref{Theorem-existence-result}, we use the degree theory for
nonlinear elliptic equation developed in \cite{Li-1989} and the proof
here is similar to \cite{Chen-Li-Wang-2018,Chen-Tu-Xiao-2021,Tu-2021}.
  Recall $B_{\lambda^{-1}}=\{X\in\mathbb{R}^{n+1}\mid |X|<\lambda^{-1}\}$. It follows from Lemma \ref{Bound} that every strictly $\lambda$-convex, origin-symmetric hypersurface $ \Sigma=\{\rho(x)x\mid x\in\mathbb{S}^n\}$ is contained in $B_{\lambda^{-1}}$. Therefore, we consider the family of equations for $0\leq t\leq 1$
\begin{equation}\label{Eq-f-t}
    \sigma_k\left(\mathcal{W}-\lambda I\right)=f_t (X)
    =\left(t f^{-\frac{1}{k}}(X)+(1-t)(C_n^k)^{-\frac{1}{k}}
    (|X|^{-1}-\lambda)^{-2}\right)^{-k},
\end{equation}
where $0<|X|<\lambda^{-1}$.

\subsubsection{\textbf{$C^0$ Estimates}}
\begin{proposition}\label{lower-upper-bound}
  Under the assumptions of Theorem \ref{Theorem-existence-result},
    if the strictly $\lambda$-convex, origin-symmetric hypersurface $\Sigma=\{\rho(x)x\mid x\in\mathbb{S}^n\}\subset\mathbb{R}^{n+1}$ satisfies \eqref{Eq-f-t}, then
  \begin{equation*}
    r_1<\rho(x)<r_2\quad \text{for all }x\in\mathbb{S}^n.
  \end{equation*}
\end{proposition}
\begin{proof}
  Assume $\rho(x)$ attains its maximum $\rho_{0}$ at $x_0\in\mathbb{S}^n$. By \eqref{II-h-i-j},
  \begin{equation}\label{rho-max}
    \mathcal{W}(X_0)-\lambda I
  %=\frac{1}{\rho_{\max}}(\delta_j^i-u_{ij})-\lambda \delta_j^i 
  \geq (\rho_{0}^{-1}-\lambda)I,
  \end{equation}
  where $X_0=\rho_0 x_0$.
  It follows from Lemma \ref{Bound} that $\rho_{0}^{-1}-\lambda>0$.
  Therefore,
  \begin{equation}\label{rho-max-sigma-k}
    \sigma_k\left(\mathcal{W}(X_0)-\lambda I \right)\geq
    C_n^k (\rho_{0}^{-1}-\lambda)^k.
  \end{equation}
  Now, suppose for contradiction that $\rho_{0} \geq r_2$. Then
  \begin{equation}\label{contradiction-I}
    f ^{-\frac{1}{k}}(X_0)>(C_n^k)^{-\frac{1}{k}}(\rho_{0}^{-1}-\lambda)^{-1},
    \quad
    (C_n^k)^{-\frac{1}{k}}
    (\rho_{0}^{-1}-\lambda)^{-2}>
    (C_n^k)^{-\frac{1}{k}}(\rho_{0}^{-1}-\lambda)^{-1},
  \end{equation}
  where we used \eqref{assumption-f-1} and the fact that $r_2>(\lambda+1)^{-1}$.
  By \eqref{Eq-f-t} and \eqref{contradiction-I},
  \begin{equation*}
    \sigma_k\left(\mathcal{W}(X_0)-\lambda I \right)<
    C_n^k (\rho_{0}^{-1}-\lambda)^k,
  \end{equation*}
  which contradicts \eqref{rho-max-sigma-k}. Hence, $\max_{\mathbb{S}^n}\rho=\rho_0<r_2$.
  A symmetric argument yields $\min_{\mathbb{S}^n}\rho>r_1$. This completes the proof.
\end{proof}

In applying degree theory to prove Theorem \ref{Theorem-existence-result}, the following uniqueness result is essential.
\begin{proposition}\label{Uni}
For $t=0$, there exists a unique strictly $\lambda$-convex, origin-symmetric hypersurface $\Sigma=\{X\in\mathbb{R}^{n+1}\mid |X|=(\lambda+1)^{-1}\}$ satisfying \eqref{Eq-f-t}.
\end{proposition}
\begin{proof}
  Let $\Sigma=\{\rho(x)x\mid x\in\mathbb{S}^n\}$ be a strictly $\lambda$-convex, origin-symmetric hypersurface satisfying
  \begin{equation}\label{Eq-t0}
    \sigma_k(\mathcal{W}-\lambda I)=f_0(X)=C_n^k(|X|^{-1}-\lambda)^{2k}.
  \end{equation}
  Assume $\rho$ attains its maximum $\rho_{\max}$ at $x_0 \in
\mathbb{S}^n$. 
It follows from Lemma \ref{Bound} that $\rho_{\max}^{-1}-\lambda>0$. Let $X_0=\rho_{\max}x_0$.
By \eqref{II-h-i-j},
\begin{equation}\label{rho-max-t0}
\sigma_k(\mathcal{W}(X_0)-\lambda I)\geq C_n^k (\rho_{\max}^{-1}-\lambda)^k.
\end{equation}
It follows from \eqref{Eq-t0} and \eqref{rho-max-t0} that $\rho_{\max}\leq (\lambda+1)^{-1}$. Similarly, $\rho_{\min}\geq (\lambda+1)^{-1}$.
Therefore, $\rho_{\max}=\rho_{\min}=(\lambda+1)^{-1}$.
This completes the proof.
\end{proof}

\subsubsection{\textbf{$C^1$ Estimates}}
\begin{proposition}\label{C^1-estimates}
If $\Sigma=\{\rho(x)x\mid x\in\mathbb{S}^n\}\subset\mathbb{R}^{n+1}$ is a strictly $\lambda$-convex, origin-symmetric hypersurface, then
\begin{equation*}
\max_{\mathbb{S}^n}|D\rho| < \lambda^{-2}(\min_{\mathbb{S}^n}\rho)^{-1}.
\end{equation*}
\end{proposition}
\begin{proof}
  Recall $u=\ln\rho$.
  Assume that $x_0$ is the maximum point of $|Du|^2$. Next, the calculation is performed at  $x_0$.
We have $\sum_{l=1}^{n}u_lu_{lj}=0$
%\begin{equation*}
%\sum_{l=1}^{n}u_lu_{lj}=0
%\end{equation*}
for all $1\leq j\leq n$, which implies
\begin{equation*}
u_i h^{i}_{k}g^{jk}u_j=\frac{u_i}{\rho v }\left(\delta_{ik}-\sum_{s=1}^{n}(\delta_{is}
  -\frac{u_i u_s}{v^2}) u_{sk} \right)\frac{u_k}{\rho^2 v^2}
=\frac{|Du|^2}{\rho^3 v^3},
\end{equation*}
in view of
\begin{equation*}
g^{jk}u_j=\rho^{-2}\bigg(\delta_{jk}-\frac{u_j
u_k}{v^2}\bigg)u_j=\frac{u_k}{\rho^2 v^2}.
\end{equation*}
Since $\Sigma$ is strictly $\lambda$-convex, $h_j^i>\lambda \delta_j^i$. Thus,
\begin{equation*}
  \frac{|Du|^2}{\rho^3 v^3}>\frac{\lambda|Du|^2}{\rho^2 v^2},
\end{equation*}
which implies that
\begin{equation}\label{C-1-neq-I}
  \rho v<\lambda^{-1}.
\end{equation}
Therefore, by \eqref{C-1-neq-I} and Lemma \ref{Bound} we have
\begin{equation*}
  \max_{\mathbb{S}^n}|D\rho|=\max_{\mathbb{S}^n}(\rho|Du|)
  \leq (\max_{\mathbb{S}^n}\rho)(\max_{\mathbb{S}^n}|Du|)
  < \lambda^{-2}(\min_{\mathbb{S}^n}\rho)^{-1}.
\end{equation*}
\end{proof}

\subsubsection{\textbf{$C^2$ Estimates}}

Let $\Omega_{r_1,r_2}=\{X\in\mathbb{R}^{n+1}\mid r_1\leq |X|\leq r_2\}$. An immediate consequence of Theorem \ref{Estimate-Curvature} is the following proposition.
\begin{proposition}\label{C-2-estimates-f}
  Under the assumptions of Theorem \ref{Theorem-existence-result},
    if the strictly $\lambda$-convex, origin-symmetric hypersurface $\Sigma=\{\rho(x)x\mid x\in\mathbb{S}^n\}\subset\mathbb{R}^{n+1}$ satisfies \eqref{Eq-f-t}, then there exists a constant $C$ depending on $n$, $\lambda$, $k$, $r_1$, $r_2$, $\Vert f^{-\frac{1}{k}}\Vert_{C^2(\Omega_{r_1,r_2})}$, and $\inf_{\Omega_{r_1,r_2}}f$ such that
\begin{equation*}
\max_{X\in\Sigma}|\kappa_i(X)|\leq C,\quad1\leq i\leq n,
\end{equation*}
where $\kappa_i~(1\leq i\leq n)$  are the principal curvatures of $\Sigma$.
\end{proposition}

\subsection{The Constant Rank Theorem}\label{Full-Rank-Theorem}

Let \(  W = \mathcal{W} - \lambda I  \) with components \(  W_{ij}  \), and define
\[  
\tilde{F}(W) = -\sigma_k^{-\frac{1}{k}}(W), \quad 
\tilde{F}^{\alpha\beta} = \frac{\partial \tilde{F}(W)}{\partial W_{\alpha\beta}}, \quad 
\tilde{F}^{\alpha\beta,rs} = \frac{\partial^2 \tilde{F}(W)}{\partial W_{\alpha\beta} \partial W_{rs}}.
  \]
%and
%\begin{eqnarray*}
%F^{\alpha\beta}=\frac{\partial F}{\partial h_{\alpha\beta}},~F^{\alpha\beta,rs}=\frac{\partial^2 F}{\partial h_{\alpha\beta}\partial h_{rs}},~ \dot\psi^s=\frac{\partial\psi}{\partial \mu_s},~ \ddot\psi^{sl}=\frac{\partial^2 \psi}{\partial\mu_s\partial\mu_l}.
%\end{eqnarray*}
We rewrite equation \eqref{Eq-f-t} as
\begin{equation}\label{manzhi}
\tilde{F}(W)=-\sigma_k^{-\frac{1}{k}}(W)
=-f_t^{-\frac{1}{k}}(X).
\end{equation}

\begin{proposition}\label{rank}
    Under hypotheses mentioned in Theorem \ref{Theorem-existence-result},
     if $\Sigma=\{\rho(x)x\mid x\in\mathbb{S}^n\}\subset\Omega_{r_1,r_2}$ is an origin-symmetric hypersurface satisfying equation \eqref{manzhi} and $W$ is non-negative definite, then $W$ is of full rank.
\end{proposition}
\begin{proof}
Since the proof is similar to Theorem $1.2$ in \cite{CaffGpMa}, in order to maintain completeness, we provide the outline of the proof here.
Let $z_0\in \Sigma$ be a point where $W$ is of minimal rank $l$. We pick an open neighborhood $O$ of $z_0$, for any $z\in O$ and let $\tilde{\kappa}_1\leq\cdots\leq\tilde{\kappa}_n$ be the eigenvalues of $W$ at $z$.
There is a constant $C$ depending on $\lambda$, $\Vert \rho \Vert_{C^3(\mathbb{S}^n)}$, $\Vert (f_t)^{-1/k} \Vert_{C^2}$, and $n$ such that $\tilde{\kappa}_n\geq\tilde{\kappa}_{n-1}\geq
\cdots\geq\tilde{\kappa}_{n-l+1}\geq C$. Let $G=\{ n-l+1,\dots, n-1,n  \}$ and $B=\{1,\dots, n-l \}$ be the ``good" and ``bad" sets of indices, respectively. Let $\Lambda_G=(\tilde{\kappa}_{n-l+1},\dots,\tilde{\kappa}_n )$ be the good eigenvalues of $W$ at $z$, for simplicity of notation, we also write $G=\Lambda_G$ if there is no confusion.

 As in inequality (2.5) of \cite{CaffGpMa}, if $O$ is sufficiently small, we may choose a positive constant $A$ such that
 \begin{equation*}
     \min_\alpha \tilde{F}^{\alpha\alpha}\geq \frac{100}{A} \sum_{\alpha,\beta,s,\xi}|\tilde{F}^{\alpha\beta,s\xi}(W(X))|,
     \quad\forall~X\in O.
 \end{equation*}
 Then we consider the auxiliary function
\begin{equation*}
    \Phi(X)=\sigma_{l+1}(W)+A\sigma_{l+2}(W).
\end{equation*}

Let $y\in O$, for two functions $\zeta_1$ and $\zeta_2$ defined in an open set $O\subset \Sigma$, if there exist positive constants $c_1$ and $c_2$ such that
\begin{equation}\label{zeta}
    (\zeta_1-\zeta_2)(y)\leq (c_1\abs{\nabla\Phi}+c_2\Phi)(y),
\end{equation}
then we say that $\zeta_1(y)\lesssim \zeta_2(y)$. We also write $\zeta_1(y)\sim \zeta_2(y)$ if $\zeta_1(y)\lesssim \zeta_2(y)$ and $\zeta_2(y)\lesssim \zeta_2(y)$. If \eqref{zeta} holds in $O$, with $c_1$ and $c_2$ depending only on $\lambda$, $\Vert \rho \Vert_{C^3(\mathbb{S}^n)}$, $\Vert (f_t)^{-1/k} \Vert_{C^2}$, $n$ and $C_0$ (independently of $y$ and $O$), then we write $\zeta_1\lesssim \zeta_2$. If $\zeta_1\lesssim\zeta_2$ and $\zeta_2\lesssim\zeta_1$, we say that $\zeta_1\sim\zeta_2$.
In the following, all calculations are at $z$ using the relation $\lesssim$, with the understanding that constants in \eqref{zeta} are under control.

We want to show that
\begin{equation}\label{Ineq-full-rank-I}
    \frac{1}{\sigma_l(G)}\sum_{\alpha=1}^{n}
    \tilde{F}^{\alpha\alpha}\Phi_{\alpha\alpha}\lesssim 0.
\end{equation}
 We can choose an orthonormal frame $\{\widetilde{e}_1,\dots,\widetilde{e}_n\}$ in the neighborhood of  $z\in \Sigma$ such that $W$ is diagonal at $z$.
Similar to (2.19) in \cite{CaffGpMa}, we have
\begin{equation}\label{F-Phi}
    \begin{split}
        \sum_{\alpha=1}^{n}\tilde{F}^{\alpha\alpha}\Phi_{\alpha\alpha}\sim& A\sum_{\alpha=1}^n\sum_{i=1}^n \tilde{F}^{\alpha\alpha}\sigma_{l+1}(W|i)W_{ii\alpha\alpha}
        +\sum_{\alpha=1}^n \tilde{F}^{\alpha\alpha}\bigg[\sigma_l(G)(\sum_{i\in B}W_{ii\alpha\alpha}\\&-A\sum_{i,j\in B}W_{ij\alpha}^2)
        -\sigma_{l-1}(G)\sum_{i,j\in B}W_{ij\alpha}^2
       -2\sum_{i\in B,j\in G}\sigma_{l-1}(G|j)W_{ij\alpha}^2\bigg].
    \end{split}
\end{equation}
It follows from \eqref{Derivative-commutation-formula} that
\begin{equation}\label{W-commutation-formula}
    \begin{split}
        W_{ii\alpha\alpha}&=h_{ii\alpha\alpha}
        =h_{\alpha\alpha ii}+h_{\alpha\alpha}h_{ii}^2-h_{ii}h_{\alpha\alpha}^2\\
        &=W_{\alpha\alpha ii}-\lambda^2 W_{\alpha\alpha}-\lambda W_{\alpha\alpha}^2+W_{\alpha\alpha}W_{ii}^2
        -W_{\alpha\alpha}^2W_{ii}+\lambda^2 W_{ii}+\lambda W_{ii}^2.
    \end{split}
\end{equation}
By equation \eqref{manzhi},
\begin{equation}\label{manzhi-Second-order-derivative}
  \tilde{F}^{\alpha\alpha}W_{\alpha\alpha ii}=(-f_t^{-\frac{1}{k}})_{ii}-
  \tilde{F}^{\alpha\beta,rs}W_{\alpha\beta i}W_{rsi}.
\end{equation}
From \eqref{W-commutation-formula}, \eqref{manzhi-Second-order-derivative}, and the fact that $\sigma_{l+1}(W|i)\sim 0$ for $1\leq i\leq n$,
\begin{equation}\label{A-F-sigma}
  A\sum_{\alpha=1}^n\sum_{i=1}^n \tilde{F}^{\alpha\alpha}\sigma_{l+1}(W|i)W_{ii\alpha\alpha}\sim 0.
\end{equation}
Note that
\begin{equation}\label{B-Wii}
  W_{ii}\sim 0\quad\text{for}\quad i\in B.
\end{equation}
Substituting \eqref{W-commutation-formula}-\eqref{B-Wii} into \eqref{F-Phi}, we obtain
\begin{equation*}\label{xue555}
    \begin{split}
            \sum_{\alpha=1}^n \tilde{F}^{\alpha\alpha}\Phi_{\alpha\alpha} \sim& \sigma_l(G)\bigg[\sum_{i\in B}(-f_t^{-\frac{1}{k}})_{ii}-\sum_{i\in B}\sum_{\alpha,\beta,r,s=1}^n \tilde{F}^{\alpha\beta,rs}W_{\alpha\beta i}W_{rsi}
            \\
            & -(n-l)\lambda^2\sum_{\alpha=1}^{n}
            \tilde{F}^{\alpha\alpha}W_{\alpha\alpha}-(n-l)\lambda \tilde{F}^{\alpha\alpha}W_{\alpha\alpha}^2\\
            &-A\sum_{\alpha=1}^n\sum_{i,j\in B}\tilde{F}^{\alpha\alpha}W_{ij\alpha}^2\bigg]
            -\sigma_{l-1}(G)\sum_{\alpha=1}^n\sum_{i,j\in B}\tilde{F}^{\alpha\alpha}W_{ij\alpha}^2\\
            &
            -2\sum_{\alpha=1}^n\sum_{i\in B,j\in G}\sigma_{l-1}(G|j)\tilde{F}^{\alpha\alpha}W_{ij\alpha}^2.
    \end{split}
\end{equation*}
Similar to (2.25) in \cite{CaffGpMa}, we have
\begin{equation*}
    \begin{split}
    \frac{1}{\sigma_l(G)}\sum_{\alpha=1}^n
    \tilde{F}^{\alpha\alpha}\Phi_{\alpha\alpha}
    &\sim\sum_{i \in B}(-f_t^{-\frac{1}{k}})_{ii}-(n-l)\lambda^2\sum_{\alpha=1}^{n}
            \tilde{F}^{\alpha\alpha}W_{\alpha\alpha}-(n-l)\lambda \tilde{F}^{\alpha\alpha}W_{\alpha\alpha}^2\\
    &\quad-\sum_{i\in B}I_i-\frac{A}{2}\sum_{\alpha=1}^n\sum_{i,j\in B}\tilde{F}^{\alpha\alpha}W_{ij\alpha}^2,
    \end{split}
\end{equation*}
where
\[
    I_i=\sum_{\alpha,\beta\in G}\tilde{F}^{\alpha\alpha\beta\beta}W_{\alpha\alpha i}W_{\beta\beta i}+2\sum_{\alpha,\beta\in G,\alpha<\beta}\frac{\tilde{F}^{\alpha\alpha}-\tilde{F}^{\beta\beta}}
    {W_{\alpha\alpha}-W_{\beta\beta}}W_{\alpha\beta i}^2+2\sum_{\alpha,\beta\in G}\frac{\tilde{F}^{\beta\beta}W_{\alpha\beta i}^2}{W_{\alpha\alpha} }.
\]
As in \cite{CaffGpMa},
\begin{equation*}
    I_i\gtrsim 0.
\end{equation*}
%Thus
%\begin{equation*}
    %\frac{1}{\sigma_l(G)}\sum_{\alpha=1}^nF^{\alpha\alpha}\Phi_{\alpha\alpha}
    %\lesssim\sum_{i \in B}(-f_t^{-\frac{1}{k}})_{ii}-(n-l)\lambda^2\sum_{\alpha=1}^{n}
            %F^{\alpha\alpha}W_{\alpha\alpha}.
%\end{equation*}
%Since $\sum_{\alpha=1}^{n}
            %F^{\alpha\alpha}W_{\alpha\alpha}=f_t^{-\frac{1}{k}}>0$,
%we have
Therefore,
\begin{equation}\label{leqpsi}
    \frac{1}{\sigma_l(G)}\sum_{\alpha=1}^n\tilde{F}^{\alpha\alpha}
    \Phi_{\alpha\alpha}\lesssim\sum_{i \in B}(-f_t^{-\frac{1}{k}})_{ii}.
\end{equation}
%Similar to the proof of Proposition \ref{lower-upper-bound}, and noting that $W \geq 0$, we find that for the hypersurface $\Sigma = \{\rho(x)x \mid x \in \mathbb{S}^n\} \subset \Omega_{r_1, r_2}$ satisfying \eqref{manzhi},
%\begin{equation}
%r_1 < \rho(x) < r_2 \quad \text{for} \quad x \in \mathbb{S}^n.
%\end{equation}
%This implies that we can use \eqref{assumption-f-2}.
 Let $\omega(X)=(|X|^{-1}-\lambda)^{-2}$.
By \eqref{Eq-f-t},
\begin{equation}\label{full-rank-f-t-omega}
    \begin{split}
        (-f_t^{-\frac{1}{k}})_{ii}
        &=\operatorname{Hess}_{\bar{g}}(-f_t^{-\frac{1}{k}})
        (\widetilde{e_i},\widetilde{e}_i)
        -h_{ii}\partial_\nu(-f_t^{-\frac{1}{k}})\\
        %&=\operatorname{Hess}_{\bar{g}}(-f_t^{-\frac{1}{k}})
        %(\widetilde{e_i},\widetilde{e}_i)
        %-(W_{ii}+\lambda)\partial_\nu(-f_t^{-\frac{1}{k}})\\
        &=-t\left(\operatorname{Hess}_{\bar{g}}f^{-\frac{1}{k}}
        (\widetilde{e_i},\widetilde{e}_i)
        -\lambda\partial_{\nu}f^{-\frac{1}{k}}\right)+W_{ii}
        \partial_{\nu}f_t^{-\frac{1}{k}} \\
        &\quad -(1-t)(C_n^k)^{-\frac{1}{k}}
        \left(\operatorname{Hess}_{\bar{g}}\omega(\widetilde{e_i},\widetilde{e}_i)
        -\lambda\partial_{\nu}\omega \right).
    \end{split}
\end{equation}
 It follows from \eqref{assumption-f-2} that
\begin{equation}\label{full-rank-f}
  \operatorname{Hess}_{\bar{g}}f^{-\frac{1}{k}}
        (\widetilde{e_i},\widetilde{e}_i)\geq\lambda|\bar{\nabla}f^{-\frac{1}{k}}|
        _{\bar{g}}\geq\lambda\langle\bar{\nabla}f^{-\frac{1}{k}},\nu\rangle
        =\lambda\partial_{\nu}f^{-\frac{1}{k}}.
\end{equation}
We obtain by direct calculation that
\begin{equation*}
  \operatorname{Hess}_{\bar{g}}\omega\geq
  \left(\lambda|\bar{\nabla}\omega|_{\bar{g}}\right)\bar{g}
  \quad\text{for}\quad 0<|X|<\lambda^{-1},
\end{equation*}
which implies that
\begin{equation}\label{full-rank-omega}
  \operatorname{Hess}_{\bar{g}}\omega
        (\widetilde{e_i},\widetilde{e}_i)\geq \lambda|\bar{\nabla}\omega|_{\bar{g}}
        \geq\lambda\langle\bar{\nabla}\omega,\nu\rangle=
        \lambda\partial_{\nu}\omega.
\end{equation}
Combining \eqref{B-Wii}-\eqref{full-rank-omega}, we obtain \eqref{Ineq-full-rank-I}.
%\begin{equation*}
%\frac{1}{\sigma_l(G)}\sum_{\alpha=1}^n
%F^{\alpha\alpha}\Phi_{\alpha\alpha}\lesssim 0.
%\end{equation*}
The strong minimum principle implies that $W$ is of constant rank. Finally, assume $\rho(x)$ attains its maximum $\rho_{0}$ at $x_0 \in \mathbb{S}^n$, \eqref{rho-max} implies that $W$ is of full rank at $X_0=\rho_{0}x_0$, hence $W$ is of full rank.
\end{proof}

\subsection{Existence result for equation \eqref{Eq}}\label{proof-existence}
In this subsection, we give the proof of Theorem \ref{Theorem-existence-result} by the degree theory.
 We define
\begin{equation*}
  \mathcal{B}^{2,\alpha}(\mathbb{S}^n)=\{\rho\in C^{2,\alpha}(\mathbb{S}^n)\mid \rho\text{ is even} \}
\end{equation*}
and
\begin{equation*}
  \begin{split}
  \mathcal{B}_0^{4,\alpha}(\mathbb{S}^n)=\big\{
  \rho\in C^{4,\alpha}(\mathbb{S}^n)\mid \Sigma=\{\rho(x)x\mid x\in\mathbb{S}^n\}\text{ is strictly $\lambda$-convex and }
    \rho\text{ is even} \big\}.
  \end{split}
\end{equation*}
\noindent The operator
\begin{equation*}
  \mathcal{L}(\cdot, t):
\mathcal{B}_{0}^{4,\alpha}(\mathbb{S}^n)\rightarrow
\mathcal{B}^{2,\alpha}(\mathbb{S}^n)
\end{equation*}
is defined by
\begin{equation*}
\mathcal{L}(\rho, t)=\sigma_k(\mathcal{W}-\lambda I)-f_t(X).
\end{equation*}
From Proposition \ref{lower-upper-bound},
Proposition \ref{C^1-estimates}, Proposition \ref{C-2-estimates-f}, Schauder estimates, and Evans-Krylov theory \cite{Evans-1982,
Krylov-1983}, we conclude that there exists a constant $R$ such that
\begin{eqnarray}\label{C2+}
\Vert \rho\Vert_{C^{4,\alpha}(\mathbb{S}^n)}< R
\end{eqnarray}
for any strictly $\lambda$-convex, origin-symmetric hypersurface 
$\Sigma=\{\rho(x)x\mid x\in\mathbb{S}^n\}$ satisfying \eqref{Eq-f-t}.
 Let
\begin{equation*}
  \mathcal{O}_R=\{\rho \in \mathcal{B}_{0}^{4,\alpha}(\mathbb{S}^n)\mid r_1<\rho<r_2,~
\Vert\rho\Vert_{C^{4,\alpha}(\mathbb{S}^n)}<R\},
\end{equation*}
 which is an open set
of ~$\mathcal{B}_{0}^{4,\alpha}(\mathbb{S}^n)$. It follows from Proposition \ref{lower-upper-bound}, Proposition \ref{rank}, and \eqref{C2+} that $\mathcal{L}(\rho, t)=0$ has no solution on $\partial\mathcal{O}_R$, which implies that the degree $\deg(\mathcal{L}(\cdot, t), \mathcal{O}_R, 0)$ is well-defined for $0\leq t\leq 1$.
 %Suppose there is a $\lambda$-convex, origin-symmetric hypersurface $\bar{\Sigma}=\{\bar{\rho}(x)x\mid x\in\mathbb{S}^n,~r_1\leq \bar{\rho} \leq r_2,~\Vert\bar{\rho}\Vert_{C^{4,\alpha}(\mathbb{S}^n)}\leq R\}$ satisfying $\mathcal{L}(\bar{\rho}, t)=0$. It follows from Proposition \ref{rank} that $\bar{\Sigma}$ is strictly $\lambda$-convex. By Proposition \ref{lower-upper-bound} and \eqref{C2+}, we obtain $r_1< \bar{\rho} < r_2$ and
%Therefore, $\mathcal{L}(\rho, t)=0$ has no solution on $\partial\mathcal{O}_R$, which implies that the degree $\deg(\mathcal{L}(\cdot, t), \mathcal{O}_R, 0)$ is
%well-defined for $0\leq t\leq 1$. 
From Proposition 2.2 in \cite{Li-1989}, we obtain
\begin{eqnarray*}
\deg\big(\mathcal{L}(\cdot, 1), \mathcal{O}_R, 0\big)=\deg\big(\mathcal{L}(\cdot, 0), \mathcal{O}_R,
0\big).
\end{eqnarray*}

Proposition \ref{Uni} shows that $\rho_0=(\lambda+1)^{-1}$ is the unique solution to \eqref{Eq-f-t} for $t=0$.
Next, we compute the linear operator $L_{\rho_0}$ of $\mathcal{L}(\rho,0)$ at $\rho=\rho_0$. 
%Let $W[\rho]=\mathcal{W}-\lambda I$. Then the components of $ W[\rho]$ are $W_{ij}[\rho]=h_j^i-\lambda\delta_j^i$. 
Direct calculation shows that
\begin{equation*}
  \begin{split}
  L_{\rho_0}(w)&=\frac{d}{d\epsilon}{\bigg |}_{\epsilon=0}\mathcal{L}(\rho_0+\epsilon w,0) 
  %&=\frac{\partial\sigma_k(W[\rho_0])}{\partial W_{ij}[\rho_0]}\frac{d}{d\epsilon}{\bigg |}_{\epsilon=0}
  %W_{ij}[\rho_0+\epsilon w]+2kC_n^k\rho_0^{-2}w \\
  %&=-\frac{\partial\sigma_k(W[\rho_0])}{\partial W_{ij}[\rho_0]}\rho_0^{-2}(w_{ij}+w\delta_{ij})
  %+2kC_n^k\rho_0^{-2}w \\
  =kC_n^kn^{-1}(\lambda+1)^2 (-\Delta_{\mathbb{S}^n}w+nw),
  \end{split}
\end{equation*}
which implies that $L_{\rho_0}$ is an invertible negatively elliptic operator. By Proposition 2.3 in \cite{Li-1989},
\begin{equation*}
  \deg\big(\mathcal{L}(\cdot, 0), \mathcal{O}_R,
0\big)=\deg\big(L_{\rho_0}, \mathcal{O}_R,
0\big)=\pm 1,
\end{equation*}
which implies
 that $\deg\big(\mathcal{L}(\cdot, 1), \mathcal{O}_R, 0\big)\neq 0$. Therefore, $\mathcal{L}(\rho,1)=0$ has at least one solution $\rho\in\mathcal{O}_R$. This completes the proof of Theorem \ref{Theorem-existence-result}.
 
  \textbf{Acknowledgements}
I am grateful to Professor Qiang Tu for his consistent encouragement and support throughout this research.

\end{document}